\documentclass[11pt]{article}

\usepackage[letterpaper,margin=1in]{geometry}
\usepackage{amsmath,amssymb,amsthm,mathtools,bm}
\usepackage{algorithm}
\usepackage{algpseudocode}
\usepackage{booktabs}
\usepackage{enumitem}
\usepackage{graphicx}
\usepackage{subcaption}
\usepackage{microtype}
\usepackage{xcolor}
\usepackage{aliascnt}
\usepackage[numbers,sort&compress]{natbib}
\usepackage[hidelinks]{hyperref}
\usepackage[nameinlink,capitalise,noabbrev]{cleveref}

\makeatletter
\renewcommand{\theHALG@line}{\thealgorithm.\arabic{ALG@line}}
\makeatother

\newtheorem{theorem}{Theorem}[section]
\newaliascnt{lemma}{theorem}
\newtheorem{lemma}[lemma]{Lemma}
\aliascntresetthe{lemma}
\newaliascnt{proposition}{theorem}
\newtheorem{proposition}[proposition]{Proposition}
\aliascntresetthe{proposition}
\newaliascnt{corollary}{theorem}
\newtheorem{corollary}[corollary]{Corollary}
\aliascntresetthe{corollary}
\newaliascnt{definition}{theorem}
\newtheorem{definition}[definition]{Definition}
\aliascntresetthe{definition}
\newaliascnt{assumption}{theorem}
\newtheorem{assumption}[assumption]{Assumption}
\aliascntresetthe{assumption}
\newaliascnt{remark}{theorem}
\newtheorem{remark}[remark]{Remark}
\aliascntresetthe{remark}

\crefname{theorem}{theorem}{theorems}
\Crefname{theorem}{Theorem}{Theorems}
\crefname{lemma}{lemma}{lemmas}
\Crefname{lemma}{Lemma}{Lemmas}
\crefname{proposition}{proposition}{propositions}
\Crefname{proposition}{Proposition}{Propositions}
\crefname{corollary}{corollary}{corollaries}
\Crefname{corollary}{Corollary}{Corollaries}
\crefname{definition}{definition}{definitions}
\Crefname{definition}{Definition}{Definitions}
\crefname{assumption}{assumption}{assumptions}
\Crefname{assumption}{Assumption}{Assumptions}
\crefname{remark}{remark}{remarks}
\Crefname{remark}{Remark}{Remarks}
\crefname{algorithm}{algorithm}{algorithms}
\Crefname{algorithm}{Algorithm}{Algorithms}

\newcommand{\E}{\mathbb{E}}
\newcommand{\Pp}{\mathbb{P}}
\newcommand{\R}{\mathbb{R}}

\newcommand{\1}{\mathbf{1}}
\newcommand{\eps}{\varepsilon}
\newcommand{\calA}{\mathcal{A}}

\newcommand{\calE}{\mathcal{E}}
\newcommand{\calF}{\mathcal{F}}
\newcommand{\calG}{\mathcal{G}}

\newcommand{\calQ}{\mathcal{Q}}

\newcommand{\calU}{\mathcal{U}}
\newcommand{\calV}{\mathcal{V}}

\newcommand{\calZ}{\mathcal{Z}}
\newcommand{\Sph}{\mathbb{S}}

\newcommand{\argmax}{\operatorname*{arg\,max}}
\newcommand{\dist}{\operatorname{dist}}

\newcommand{\ri}{\operatorname{ri}}

\newcommand{\DACS}{\textsc{Dacs}}

\newcommand{\OT}{\mathrm{OT}}

\allowdisplaybreaks

\begin{document}
\pagenumbering{gobble}

\begin{titlepage}
\thispagestyle{empty}
\begin{center}
{\LARGE\bfseries Doubly-Anytime Dual Optimization for Sequential Partial Identification\par}
\vspace{1em}
{\large Zhiheng Zhang\par}
\end{center}
\vspace{2em}
\begin{abstract}
Partial identification replaces a single estimand by the image of all latent worlds compatible with the observed law.  In sequential deployments, however, the analyst does not merely estimate this set: at every sample size, an optimization algorithm searches over a data-dependent class of dual witnesses and may stop as soon as the current conclusion is actionable.  Validity must therefore survive three coupled choices---the latent world, the selected witness, and the stopping time---while computation may itself terminate before the dual program is solved exactly.

We give an algorithmic framework for this problem.  A partially identified object is represented as a finite-dimensional conic inverse image, and every approximate dual iterate is converted into an observable support-function certificate by adding a computable cone-feasibility residual.  For a dictionary of $d$ bounded observable features, we prove a stitched confidence sequence that is uniform over the entire continuum of sparse linear certificates and has radius
\[
    \mathcal O\!\left(
      \sqrt{\frac{\log d+\log\log t+\log(1/\delta)}{t}}
    \right).
\]
The resulting bounds are simultaneous over all sample sizes, support directions, solver iterates, and data- or computation-dependent stopping rules.  Their excess width separates restricted-dual approximation, sequential statistical complexity, optimization error, cone-feasibility error, and directional discretization.  We then exploit this decomposition algorithmically: solving only at dyadic sample sizes and only to the current statistical precision reduces the generic cumulative first-order-oracle cost through time $T$ from the from-scratch quadratic scale to $\mathcal O(T)$ per support direction, while preserving the optimal statistical order.  Matching lower bounds show that the $\log d$ cost of certificate selection and the $\log\log t$ cost of indefinite monitoring cannot generally be removed.

For discrete multi-marginal optimal-transport partial identification, the residual is the maximum violated Kantorovich inequality.  When the latent payoff factorizes over a graph of treewidth $w$, this residual is computable by max-sum dynamic programming in $\mathcal O(Km^{w+1})$ time for $K$ potential outcomes with $m$ states each.  Combining this separation oracle with ellipsoid optimization yields an oracle-polynomial, doubly-anytime algorithm whose every intermediate iterate is already a valid causal certificate.  Simulations verify stopping-time coverage, the statistical-precision stopping rule for dual optimization, and the computational gain from epochal reoptimization.
\end{abstract}

\end{titlepage}

\clearpage
\pagenumbering{arabic}
\setcounter{page}{1}

\section{Introduction}
\label{sec:introduction}

Partial identification is the natural output of many causal inverse problems.  Randomized data identify the marginal laws of potential outcomes but not their joint coupling; observational restrictions identify a family of latent confounding mechanisms rather than one mechanism; network experiments constrain, but need not determine, the interference graph.  The scientifically relevant object is therefore a set
\[
    \Theta(P)
    =
    \{\text{causal values generated by latent worlds compatible with }P\},
\]
not a point.  A classical analysis computes a fixed-sample outer bound for this set and reports it once.  Modern deployments are more demanding: data arrive continuously, the bound is repeatedly recomputed, the dual witness is selected from the same data, and the experiment stops when the current set supports a decision.

This interaction creates an algorithmic statistical problem that is absent from pointwise duality.  At sample size $t$, a solver searches over observable witnesses $u$ and returns a support bound in direction $v$.  Both $v$ and $u$ may be selected adaptively.  The solver may be stopped before exact feasibility or optimality, and the data stream may be stopped after inspecting all previous outputs.  The required statement has the quantifier order
\begin{equation}
\label{eq:intro-quantifiers}
    \Pp\!\left(
      \forall t\ge 1,\ \forall v,\ \forall m\ge 0,\ \forall q\in\calQ(P):
      \langle v,Mq\rangle
      \le U_{t,m}(v)
    \right)
    \ge 1-\delta,
\end{equation}
where $m$ indexes the optimization iterate.  A theorem only for a fixed witness, a fixed sample size, or a fully converged program does not imply \eqref{eq:intro-quantifiers}.

\paragraph{From latent ambiguity to observable certificates.}
Our starting point is a conic inverse model.  The observed law enters through a vector of observable moments
\[
    \mu(P)=\E_P\phi(Z)\in\R^d,
\]
whereas a latent variable $q$ belongs to a closed convex cone $C$ and satisfies linear restrictions
\[
    Aq=\mu(P),
    \qquad
    Bq=b.
\]
The partially identified object is the linear image
\[
    \Theta(P)=\{Mq:q\in C,\ Aq=\mu(P),\ Bq=b\}.
\]
For a support direction $v$, conic duality replaces the latent optimization over $q$ by an observable objective
\[
    \mu(P)^\top\alpha+b^\top\lambda
\]
and a cone inequality
\[
    A^\top\alpha+B^\top\lambda-M^\top v\in C^*.
\]
The coefficient vector $\alpha$ defines the observable score
$f_\alpha(z)=\alpha^\top\phi(z)$.  Thus a functional inequality in the latent space becomes an expectation of an observable random variable.

Exact dual feasibility is unnecessarily rigid for computation.  If every compatible latent point satisfies $\|q\|_Q\le R_Q$, then an arbitrary iterate $(\alpha,\lambda)$ obeys
\begin{equation}
\label{eq:intro-residual-certificate}
    h_P(v)
    \le
    \mu(P)^\top\alpha+b^\top\lambda
    +R_Q\,
      \dist_{Q,*}
      \bigl(
        A^\top\alpha+B^\top\lambda-M^\top v,
        C^*
      \bigr).
\end{equation}
The last term is a \emph{feasibility correction}.  It turns every solver iterate into a sound certificate, rather than treating all preconvergence iterates as unusable.  This elementary-looking correction is the bridge between conic duality and interruption-safe algorithms.

\paragraph{Sequential control of an optimized certificate.}
The statistical challenge is that $(\alpha,\lambda)$ is selected after observing the data.  We assume that the observable score is represented in a dictionary of $d$ bounded features and use a time-uniform coordinate process.  A dyadic stitching argument yields, with probability at least $1-\delta$,
\begin{equation}
\label{eq:intro-dictionary-cs}
    \forall t\ge 1,\ \forall\alpha\in\R^d:
    \bigl|
      (\widehat\mu_t-\mu)^\top\alpha
    \bigr|
    \le
    r_t(d,\delta)\|\alpha\|_1,
\end{equation}
where
\[
    r_t(d,\delta)
    =
    \mathcal O\!\left(
      \sqrt{
        \frac{\log d+\log\log t+\log(1/\delta)}{t}
      }
    \right).
\]
Because \eqref{eq:intro-dictionary-cs} holds for the entire continuum of coefficient vectors, it remains true after arbitrary data-dependent optimization.  Combining \eqref{eq:intro-residual-certificate} and \eqref{eq:intro-dictionary-cs} gives the computable objective
\begin{equation}
\label{eq:intro-certified-objective}
\begin{aligned}
    J_t(v;\alpha,\lambda)
    :={}&
    \widehat\mu_t^\top\alpha+b^\top\lambda
    +r_t(d,\delta)\|\alpha\|_1 \\
    &+
    R_Q\,
    \dist_{Q,*}
    \bigl(
      A^\top\alpha+B^\top\lambda-M^\top v,
      C^*
    \bigr).
\end{aligned}
\end{equation}
On one event, $J_t(v;\alpha,\lambda)$ upper-bounds the latent support value for every $t$, every $v$, and every pair $(\alpha,\lambda)$.  Therefore an optimization algorithm may choose its iterates, its stopping rule, and even its support directions adaptively without any additional union bound over the optimization trajectory.

\begin{figure}[t]
    \centering
    \includegraphics[width=0.96\linewidth]{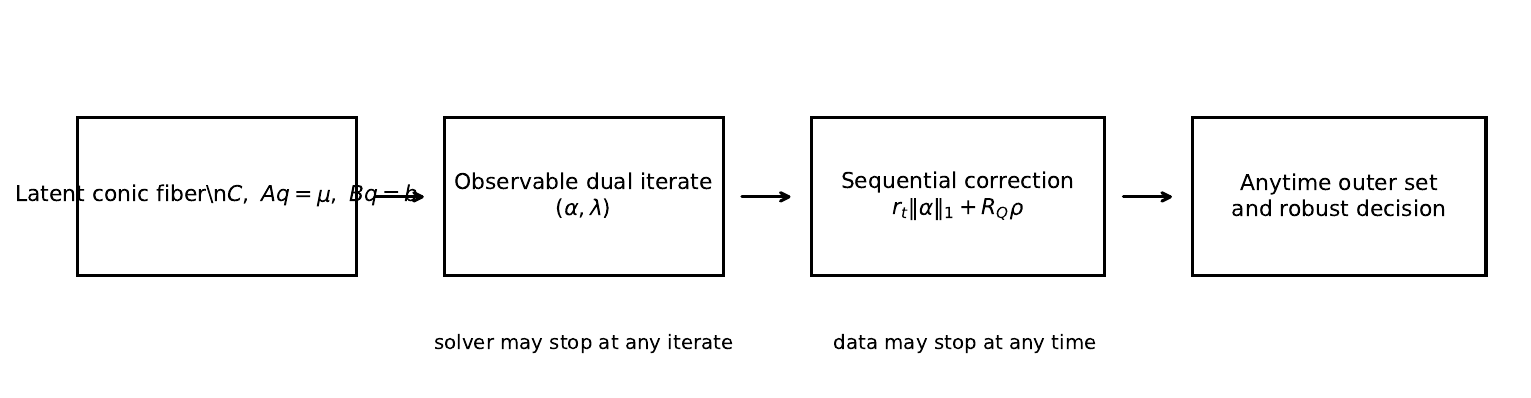}
    \caption{The reduction developed in this paper.  Conic duality turns a latent partially identified object into observable witness scores.  A stitched confidence sequence protects the entire certificate dictionary over time, while a cone-distance correction protects every optimization iterate.  The resulting support bounds remain valid under both data-dependent and computation-dependent stopping.}
    \label{fig:framework}
\end{figure}

\paragraph{The algorithmic consequence: optimize only to statistical precision.}
A sequential method that solves a fresh dual program to high precision after every observation wastes computation.  The statistical radius decreases only as $t^{-1/2}$ up to iterated logarithms, so an optimization error far below this radius cannot improve the certified set at the current sample size.  We exploit this fact in a dyadic reoptimization schedule.  The algorithm solves \eqref{eq:intro-certified-objective} only at sample sizes $1,2,4,8,\ldots$ and only until the certified optimization gap is comparable to $r_t$.  Between epochs, the same witness is rescored using the current empirical moments and the current confidence radius.

For a generic nonsmooth convex certificate problem with Lipschitz constant $L$ and domain diameter $D$, projected subgradient descent needs $\mathcal O(L^2D^2/\eps^2)$ first-order calls to reach accuracy $\eps$.  Solving from scratch at every time to accuracy $\eps_t\asymp r_t$ has a quadratic cumulative upper bound.  Dyadic statistical-precision solves require only
\[
    \mathcal O\!\left(
      \frac{L^2D^2}{B^2}T+\log T
    \right)
\]
first-order calls through time $T$ per support direction, where $B$ bounds the certificate's $\ell_1$ coefficient norm.  The reported support error remains within a constant factor of the fully reoptimized statistical rate.  This is the paper's central algorithm-design insight: the confidence sequence is not merely wrapped around an optimizer after the fact; it determines when further optimization is information-theoretically useful.

\paragraph{Structured multi-marginal transport.}
Optimal-transport partial identification gives a canonical discrete instance.  The latent variable is a coupling of $K$ potential-outcome marginals, and the dual variables are Kantorovich potentials.  For potentials $(\varphi_1,\ldots,\varphi_K)$, the feasibility residual has the explicit form
\begin{equation}
\label{eq:intro-ot-residual}
    \rho_v(\varphi)
    =
    \max_{y_1,\ldots,y_K}
    \left[
      g_v(y_1,\ldots,y_K)
      -\sum_{a=1}^K\varphi_a(y_a)
    \right]_+.
\end{equation}
Adding $\rho_v(\varphi)$ to the empirical dual objective makes every approximate potential tuple valid.  The computational bottleneck is precisely the maximization in \eqref{eq:intro-ot-residual}.  When $g_v$ factorizes on a graph of treewidth $w$, this maximization is a max-sum inference problem and can be solved by junction-tree dynamic programming in $\mathcal O(Km^{w+1})$ time for $m$ states per potential outcome.  A separation-oracle implementation of the ellipsoid method then gives polynomial-time dual optimization for constant $w$, despite the primal coupling having $m^K$ entries and the dual having $m^K$ inequalities.  Moreover, every intermediate ellipsoid or cutting-plane iterate remains a statistically valid certificate after the residual correction.

\paragraph{Contributions.}
The paper makes five theorem-level contributions.
\begin{enumerate}[leftmargin=1.8em]
    \item \textbf{Residual-corrected conic certification.}
    We formulate partial identification as a conic inverse problem and prove an approximate weak-duality theorem in which distance to the dual cone converts an arbitrary optimization iterate into a valid support certificate.  Under a standard relative-interior condition, exact conic duality recovers the closed convex identified set.

    \item \textbf{A continuum-uniform, time-uniform certificate bound.}
    We prove a stitched confidence sequence for sparse linear witness dictionaries.  It controls every data-dependent certificate simultaneously and pays only
    $\sqrt{(\log d+\log\log t+\log(1/\delta))/t}$.
    The resulting conic bounds are simultaneous over sample times, support directions, solver iterates, and joint stopping rules.

    \item \textbf{End-to-end set and decision guarantees.}
    The excess support width separates restricted-dual approximation, statistical complexity, optimization gap, cone-feasibility residual, and direction discretization.  Intersecting the halfspaces with a known radius ball fixes the otherwise-unbounded finite-direction construction.  The same decomposition controls directed Hausdorff error and robust decision value.

    \item \textbf{Statistical-precision optimization.}
    We give a doubly-anytime algorithm that reoptimizes only at dyadic sample sizes.  Under a generic first-order oracle, its cumulative work is linear in the data horizon while its set error remains at the optimal sequential statistical order.  This supplies a concrete rule for allocating computation in an indefinitely monitored inverse problem.

    \item \textbf{Structured OT algorithms and lower bounds.}
    For multi-marginal causal OT, we identify the exact feasibility residual, give a treewidth-parameterized separation oracle, and combine it with oracle-polynomial optimization.  Lower bounds show separately that the $\log d$ certificate-selection term and the $\log\log t$ monitoring term are unavoidable in general.
\end{enumerate}

\paragraph{Positioning.}
Optimal transport has long provided primal and dual characterizations of extremal couplings \citep{villani2009optimal,santambrogio2015optimal}, and recent work applies these ideas to causal partial identification and inference \citep{ji2023model,gao2025bridging,lin2025covariate}.  Our contribution is not a new Kantorovich duality theorem.  It is an interruption-safe algorithmic layer for \emph{optimized} dual programs: the witness is selected from the same sequential data, the solver need not converge before reporting, and both forms of adaptation are covered by one event.

Confidence sequences provide time-uniform control and optional-stopping validity \citep{howard2021time,howard2020chernoff,ramdas2023game}.  Anytime-valid causal methods have also been developed for point-identified and partially identified targets, including double/debiased machine learning \citep{dalal2024anytime}.  Those results control a specified estimating equation or endpoint estimator.  Here the statistical object is the value of a data-dependent conic optimization problem over a continuum of certificates, and the output is a set-valued inverse image.

Our use of separation oracles follows the optimization--separation paradigm \citep{grotschel1988geometric}.  The new role of the oracle is inferential as well as computational: its violation value is exactly the amount that must be added to make the current iterate sound.  Bounded-treewidth dynamic programming is the mechanism that makes this oracle efficient for structured multi-marginal payoffs \citep{bodlaender1996linear,chandrasekaran2012complexity}.  Finally, the statistical-precision schedule is related in spirit to classical oracle-complexity analyses of nonsmooth convex optimization \citep{nemirovski1983problem,nesterov2004introductory}, but the target accuracy here is endogenous and dictated by a time-uniform confidence process.

\paragraph{Organization.}
\Cref{sec:model} develops the conic inverse model and residual-corrected duality.  \Cref{sec:sequential} proves the stitched dictionary confidence sequence and the doubly-anytime support theorem.  \Cref{sec:algorithm} gives set reconstruction, decision guarantees, the dyadic algorithm, complexity bounds, and lower bounds.  \Cref{sec:ot} specializes the framework to structured multi-marginal OT.  \Cref{sec:experiments} reports simulations.  Complete proofs and implementation details appear in the appendices.

\section{Conic Partial Identification and Observable Certificates}
\label{sec:model}

We work with a finite-dimensional conic representation because it exposes the algorithmic structure needed later.  Measure-valued linear programs, including continuous optimal transport, fit the same algebra in suitable locally convex spaces; the finite-dimensional form is exact for discrete models and for any declared discretization or basis restriction.

\subsection{The latent inverse problem}

Let $C\subseteq\R^n$ be a closed convex cone, let
\[
    A\in\R^{d\times n},
    \qquad
    B\in\R^{p\times n},
    \qquad
    M\in\R^{k\times n},
    \qquad
    b\in\R^p,
\]
and let $\phi:\calZ\to[-1,1]^d$ be a measurable feature map.  The observed distribution $P$ enters the inverse problem only through
\begin{equation}
\label{eq:observable-moment}
    \mu(P):=\E_P\phi(Z)\in\R^d.
\end{equation}
The set of compatible latent points is
\begin{equation}
\label{eq:latent-feasible-set}
    \calQ(P)
    :=
    \left\{
      q\in C:
      Aq=\mu(P),\ Bq=b
    \right\}.
\end{equation}
The target of partial identification is the linear image
\begin{equation}
\label{eq:identified-set}
    \Theta(P)
    :=
    \{Mq:q\in\calQ(P)\}
    \subseteq\R^k.
\end{equation}

Fix a norm $\|\cdot\|_Q$ on $\R^n$ and let $\|\cdot\|_{Q,*}$ denote its dual norm.  The following boundedness assumption is used both to make the identified set compact and to convert approximate dual feasibility into a quantitative certificate.

\begin{assumption}[Bounded latent fiber]
\label{ass:bounded-fiber}
The set $\calQ(P)$ is nonempty, and there are known constants $R_Q,R_\Theta<\infty$ such that
\[
    \sup_{q\in\calQ(P)}\|q\|_Q\le R_Q,
    \qquad
    \Theta(P)\subseteq R_\Theta\mathbb B_2^k.
\]
\end{assumption}

The support function of the identified set is
\begin{equation}
\label{eq:support-function}
    h_P(v)
    :=
    \sup_{\theta\in\Theta(P)}\langle v,\theta\rangle
    =
    \sup_{q\in\calQ(P)}\langle M^\top v,q\rangle,
    \qquad v\in\Sph^{k-1}.
\end{equation}
Since $\Theta(P)$ is compact and convex, its support function determines it exactly.

\subsection{Exact and approximate dual witnesses}

The dual cone is
\[
    C^*
    :=
    \{s\in\R^n:\langle s,q\rangle\ge0\text{ for all }q\in C\}.
\]
For a support direction $v$, a dual variable is a pair
\[
    u=(\alpha,\lambda)\in\R^d\times\R^p.
\]
The vector $\alpha$ induces an observable score
\begin{equation}
\label{eq:observable-score}
    f_\alpha(z):=\alpha^\top\phi(z),
    \qquad
    \E_P f_\alpha(Z)=\mu(P)^\top\alpha.
\end{equation}
Its exact dual residual is
\begin{equation}
\label{eq:dual-residual-vector}
    r_v(\alpha,\lambda)
    :=
    A^\top\alpha+B^\top\lambda-M^\top v.
\end{equation}
The pair is exactly feasible when $r_v(\alpha,\lambda)\in C^*$.  For an arbitrary iterate, define the cone-distance residual
\begin{equation}
\label{eq:cone-distance-residual}
    \rho_v(\alpha,\lambda)
    :=
    \dist_{Q,*}
    \bigl(r_v(\alpha,\lambda),C^*\bigr)
    =
    \inf_{s\in C^*}
    \|r_v(\alpha,\lambda)-s\|_{Q,*}.
\end{equation}

\begin{definition}[Residual-corrected dual certificate]
\label{def:residual-certificate}
The population value of a residual-corrected certificate is
\begin{equation}
\label{eq:population-certificate-value}
    D_P(v;\alpha,\lambda)
    :=
    \mu(P)^\top\alpha+b^\top\lambda
    +R_Q\rho_v(\alpha,\lambda).
\end{equation}
\end{definition}

The next theorem is the deterministic core of the paper.  It differs from standard weak duality in that it applies to every, possibly infeasible, optimization iterate and quantifies exactly how much must be added to restore soundness.

\begin{theorem}[Approximate conic weak duality]
\label{thm:approx-weak-duality}
Under \Cref{ass:bounded-fiber}, for every direction $v\in\Sph^{k-1}$ and every pair $(\alpha,\lambda)$,
\begin{equation}
\label{eq:approx-weak-duality}
    h_P(v)
    \le
    \mu(P)^\top\alpha+b^\top\lambda
    +R_Q\rho_v(\alpha,\lambda).
\end{equation}
Consequently, every solver iterate defines a valid supporting halfspace for $\Theta(P)$.
\end{theorem}

The feasibility correction in \eqref{eq:approx-weak-duality} is norm matched: changing the latent norm changes the dual residual norm, but not the argument.  In probability-simplex models, the natural choice is $\|q\|_1$, for which $R_Q=1$ and the residual is measured in $\ell_\infty$.

For sharpness, define the exact dual value
\begin{equation}
\label{eq:exact-dual-value}
    d_P(v)
    :=
    \inf_{\alpha,\lambda}
    \left\{
      \mu(P)^\top\alpha+b^\top\lambda:
      r_v(\alpha,\lambda)\in C^*
    \right\}.
\end{equation}

\begin{assumption}[Conic constraint qualification]
\label{ass:slater}
For every direction of interest, the primal support problem in \eqref{eq:support-function} has a finite value and there exists $q^\circ\in\ri(C)$ satisfying
\[
    Aq^\circ=\mu(P),
    \qquad
    Bq^\circ=b.
\]
\end{assumption}

\begin{proposition}[Strong duality and set recovery]
\label{prop:strong-duality}
Under \Cref{ass:slater}, $h_P(v)=d_P(v)$ and the dual infimum is attained whenever its level sets are bounded after quotienting out linear gauge directions.  If this holds for every $v\in\Sph^{k-1}$, then
\begin{equation}
\label{eq:set-support-recovery}
    \Theta(P)
    =
    \bigcap_{v\in\Sph^{k-1}}
    \left\{
      \theta\in\R^k:
      \langle v,\theta\rangle\le d_P(v)
    \right\}.
\end{equation}
\end{proposition}

\subsection{Restricted certificate families}

Efficient algorithms rarely optimize over the entire dual space.  They use a finite dictionary, a basis expansion, bounded potentials, or a structured parameterization.  For each $v$, let
\[
    \calU_v\subseteq\R^d\times\R^p
\]
be a declared certificate domain.  We assume throughout that
\begin{equation}
\label{eq:coefficient-budget}
    \|\alpha\|_1\le B_v
    \qquad
    \text{for all }(\alpha,\lambda)\in\calU_v,
\end{equation}
where $B_v<\infty$ is known.  This coefficient budget is the bridge between statistical complexity and optimization: it is both the Lipschitz modulus of the certificate expectation with respect to the observable moments and the scale multiplying the sequential confidence radius.

The restricted exact-dual approximation error is
\begin{equation}
\label{eq:restricted-approximation-error}
    a_v
    :=
    \inf_{(\alpha,\lambda)\in\calU_v:\,\rho_v(\alpha,\lambda)=0}
    \left\{
      \mu(P)^\top\alpha+b^\top\lambda-h_P(v)
    \right\}
    \in[0,\infty].
\end{equation}
We assume $a_v<\infty$ for every reported direction.  The quantity $a_v$ is zero when the restricted family contains an exact optimal certificate; otherwise it records a genuine representation or discretization loss and cannot be removed by collecting more data or running the optimizer longer.

\begin{remark}[What the abstraction does and does not hide]
\label{rem:abstraction-boundary}
The matrices $(A,B,M)$ and the cone $C$ encode the causal or structural assumptions.  The sequential theory below does not validate those assumptions; it guarantees that, conditional on the declared inverse model, data-dependent certificate optimization and optional stopping do not introduce an additional coverage failure.  Conversely, the conic model alone gives no useful sequential guarantee until the observable expectation $\mu(P)^\top\alpha$ is controlled uniformly over the certificate class.
\end{remark}

\section{Sequential Statistical Control of Optimized Certificates}
\label{sec:sequential}

Let $(\calF_t)_{t\ge0}$ be a filtration.  At time $t$, the algorithm observes a feature vector
\[
    X_t:=\phi(Z_t)\in[-1,1]^d.
\]
We allow mild sequential dependence through a martingale-mean condition.

\begin{assumption}[Conditionally stable observable moments]
\label{ass:martingale-moments}
There exists a deterministic vector $\mu\in\R^d$ such that
\begin{equation}
\label{eq:martingale-moment-condition}
    \E(X_t\mid\calF_{t-1})=\mu
    \qquad\text{almost surely for every }t\ge1.
\end{equation}
The data $X_t$ are $\calF_t$-measurable.
\end{assumption}

The iid model is a special case.  Predictable randomized experimental designs can also be represented after using bounded inverse-probability features whose conditional expectations equal the target marginal moments.

Define
\[
    \widehat\mu_t:=\frac1t\sum_{s=1}^tX_s,
    \qquad
    \kappa(t):=1+\lfloor\log_2 t\rfloor,
\]
and, for $\delta\in(0,1)$,
\begin{equation}
\label{eq:stitched-radius}
    r_t(d,\delta)
    :=
    \sqrt{
      \frac{8}{t}
      \log\!\left(
        \frac{\pi^2d\,\kappa(t)^2}{3\delta}
      \right)
    }.
\end{equation}
The constants are chosen for a transparent proof; sharper mixture boundaries can be substituted without changing any subsequent duality or algorithmic argument.

\subsection{A stitched confidence sequence for a continuum of certificates}

\begin{theorem}[Stitched dictionary confidence sequence]
\label{thm:stitched-dictionary}
Under \Cref{ass:martingale-moments}, with probability at least $1-\delta$,
\begin{equation}
\label{eq:coordinate-cs}
    \forall t\ge1:
    \|\widehat\mu_t-\mu\|_\infty
    \le r_t(d,\delta).
\end{equation}
On the same event,
\begin{equation}
\label{eq:continuum-cs}
    \forall t\ge1,\ \forall\alpha\in\R^d:
    \bigl|
      (\widehat\mu_t-\mu)^\top\alpha
    \bigr|
    \le
    r_t(d,\delta)\|\alpha\|_1.
\end{equation}
In particular, \eqref{eq:continuum-cs} remains valid when $\alpha$ is chosen after observing the entire data history up to time $t$.
\end{theorem}

The radius satisfies
\begin{equation}
\label{eq:radius-order}
    r_t(d,\delta)
    =
    \mathcal O\!\left(
      \sqrt{
        \frac{\log d+\log\log(et)+\log(1/\delta)}{t}
      }
    \right).
\end{equation}
The $\ell_1$ geometry is not cosmetic.  A certificate class with a large number of available features but a controlled coefficient budget pays only logarithmically for the dictionary size.  Other norm pairs can be obtained from vector or matrix confidence sequences; we focus on \eqref{eq:continuum-cs} because it is elementary, sharp in its principal dependences, and preserves linear or conic optimization structure.

\subsection{A certificate objective valid at every solver iterate}

For $u=(\alpha,\lambda)\in\calU_v$, define the time-$t$ certified objective
\begin{equation}
\label{eq:certified-objective}
\begin{aligned}
    J_t(v;u)
    :={}&
    \widehat\mu_t^\top\alpha+b^\top\lambda
    +r_t(d,\delta)\|\alpha\|_1 \\
    &+
    R_Q\rho_v(\alpha,\lambda).
\end{aligned}
\end{equation}
The first line is an observable empirical objective plus a sequential complexity penalty.  The second line is a deterministic feasibility correction.  Both terms are computable from the current data and the current optimization iterate.

Let an optimization algorithm produce, for any queried direction $v$, a sequence
\[
    u_{t,0}(v),u_{t,1}(v),u_{t,2}(v),\ldots\in\calU_v.
\]
The iterates may depend arbitrarily on the data, previous directions, random bits of the solver, and all earlier certificate values.  Define
\begin{equation}
\label{eq:iterate-support-bound}
    U_{t,m}(v):=J_t\bigl(v;u_{t,m}(v)\bigr).
\end{equation}

\begin{theorem}[Doubly-anytime support certification]
\label{thm:doubly-anytime}
Under \Cref{ass:bounded-fiber,ass:martingale-moments}, with probability at least $1-\delta$,
\begin{equation}
\label{eq:doubly-anytime-event}
    \forall t\ge1,\ \forall v\in\Sph^{k-1},\ \forall m\ge0:
    h_P(v)\le U_{t,m}(v).
\end{equation}
The conclusion remains true if $v$ and $m$ are selected adaptively.  In particular, for every almost surely finite data stopping time $\tau$ and every almost surely finite solver stopping index $M_\tau$ measurable with respect to the joint data--algorithm history,
\begin{equation}
\label{eq:joint-stopping-validity}
    \Pp\!\left(
      h_P(V_\tau)
      \le
      U_{\tau,M_\tau}(V_\tau)
    \right)
    \ge1-\delta
\end{equation}
for every adaptively selected direction $V_\tau$.
\end{theorem}

No confidence budget is allocated over solver iterations.  Once the event in \Cref{thm:stitched-dictionary} holds, approximate weak duality certifies every point in the optimization space.  This is what makes the guarantee simultaneously anytime in data and in computation.

\subsection{Width of an approximately optimized certificate}

Validity alone does not guarantee usefulness.  We next quantify the price of restricted representation and incomplete optimization.  Let
\begin{equation}
\label{eq:corrected-optimum}
    J_t^*(v)
    :=
    \inf_{u\in\calU_v}J_t(v;u).
\end{equation}
Suppose the solver reports a computable nonnegative gap certificate
\begin{equation}
\label{eq:corrected-gap}
    J_t\bigl(v;u_{t,m}(v)\bigr)
    \le
    J_t^*(v)+\eps_{t,m}^{\mathrm{corr}}(v).
\end{equation}
For a first-order method, $\eps_{t,m}^{\mathrm{corr}}$ may be an a priori convergence bound; for a primal--dual conic solver, it may be a numerical duality gap.

\begin{theorem}[Support-error decomposition]
\label{thm:support-error}
On the event in \Cref{thm:stitched-dictionary}, if \eqref{eq:corrected-gap} holds, then
\begin{equation}
\label{eq:support-error-bound}
\begin{aligned}
    0
    \le{}&
    U_{t,m}(v)-h_P(v) \\
    \le{}&
    a_v
    +2B_v r_t(d,\delta)
    +\eps_{t,m}^{\mathrm{corr}}(v).
\end{aligned}
\end{equation}
The three terms are, respectively, restricted-dual approximation, sequential statistical complexity, and optimization error for the residual-corrected program.
\end{theorem}

Some solvers naturally report an uncorrected objective gap and a feasibility residual separately.  Define
\[
    \widetilde J_t(v;\alpha,\lambda)
    :=
    \widehat\mu_t^\top\alpha+b^\top\lambda
    +r_t(d,\delta)\|\alpha\|_1
\]
and let
\[
    \widetilde J_{t,\mathrm{feas}}^*(v)
    :=
    \inf_{u\in\calU_v:\,\rho_v(u)=0}
    \widetilde J_t(v;u).
\]

\begin{corollary}[Separated optimization and feasibility errors]
\label{cor:separated-errors}
If an iterate $u_{t,m}=(\alpha_{t,m},\lambda_{t,m})$ satisfies
\[
    \widetilde J_t(v;u_{t,m})
    \le
    \widetilde J_{t,\mathrm{feas}}^*(v)
    +\eps_{t,m}^{\mathrm{opt}}(v),
\]
then, on the event in \Cref{thm:stitched-dictionary},
\begin{equation}
\label{eq:separated-error-bound}
\begin{aligned}
    U_{t,m}(v)-h_P(v)
    \le{}&
    a_v
    +2B_vr_t(d,\delta)
    +\eps_{t,m}^{\mathrm{opt}}(v)\\
    &+R_Q\rho_v(u_{t,m}).
\end{aligned}
\end{equation}
\end{corollary}

The decomposition \eqref{eq:separated-error-bound} is directly actionable.  It says that further solver work is useful only while either the certified optimization gap or the feasibility correction is larger than the statistical term $B_vr_t$.  This observation drives the algorithm in \Cref{sec:algorithm}.

\section{Set Reconstruction, Decisions, and Statistical-Precision Optimization}
\label{sec:algorithm}

The previous section produces one certified support value.  We now assemble support values into an outer set, translate set accuracy into decision accuracy, and design a solver schedule that spends computation only at the statistically meaningful scale.

\subsection{From support certificates to an outer confidence set}

Let $\calV_\eta\subset\Sph^{k-1}$ be a finite, symmetric $\eta$-net: for every $w\in\Sph^{k-1}$ there is $v\in\calV_\eta$ with $\|v-w\|_2\le\eta$, and $v\in\calV_\eta$ implies $-v\in\calV_\eta$.  Standard volumetric arguments give a choice with
\begin{equation}
\label{eq:net-cardinality}
    |\calV_\eta|
    \le
    2\left(1+\frac{2}{\eta}\right)^k.
\end{equation}
At time $t$, let $m_t(v)$ be any solver iterate selected for direction $v$ and define
\begin{equation}
\label{eq:outer-set}
    \widehat\Theta_t^R
    :=
    R_\Theta\mathbb B_2^k
    \cap
    \bigcap_{v\in\calV_\eta}
    \left\{
      \theta\in\R^k:
      \langle v,\theta\rangle
      \le
      U_{t,m_t(v)}(v)
    \right\}.
\end{equation}
Intersecting with the known radius ball is essential: a finite intersection of supporting halfspaces can otherwise be unbounded, in which case a direction-net error bound is false.

For compact sets $K,L\subseteq\R^k$, let $d_H(K,L)$ denote the Euclidean Hausdorff distance.  If $K$ and $L$ are compact and convex, then
\[
    d_H(K,L)
    =
    \sup_{w\in\Sph^{k-1}}
    |h_K(w)-h_L(w)|.
\]

\begin{theorem}[Anytime-valid set reconstruction]
\label{thm:set-reconstruction}
On the event in \Cref{thm:doubly-anytime},
\begin{equation}
\label{eq:set-coverage}
    \Theta(P)\subseteq\widehat\Theta_t^R
    \qquad
    \text{for every }t\ge1.
\end{equation}
Suppose additionally that, for some $e_t\ge0$,
\begin{equation}
\label{eq:net-support-error}
    0
    \le
    U_{t,m_t(v)}(v)-h_P(v)
    \le e_t
    \qquad
    \text{for every }v\in\calV_\eta.
\end{equation}
Then
\begin{equation}
\label{eq:hausdorff-net-bound}
    d_H\bigl(\widehat\Theta_t^R,\Theta(P)\bigr)
    \le
    e_t+2R_\Theta\eta.
\end{equation}
Consequently, the coverage and distance bounds remain valid at every data- and computation-dependent stopping rule.
\end{theorem}

Combining \Cref{thm:support-error,thm:set-reconstruction} gives the end-to-end decomposition
\begin{equation}
\label{eq:end-to-end-box}
\boxed{
\begin{aligned}
    d_H\bigl(\widehat\Theta_t^R,\Theta(P)\bigr)
    \le{}&
    \underbrace{\max_{v\in\calV_\eta}a_v}_{\text{dual approximation}}
    +\underbrace{2\max_{v\in\calV_\eta}B_vr_t}_{\text{sequential statistics}}\\
    &+\underbrace{\max_{v\in\calV_\eta}
      \eps_{t,m_t(v)}^{\mathrm{corr}}(v)}_{\text{optimization}}
    +\underbrace{2R_\Theta\eta}_{\text{direction discretization}}.
\end{aligned}
}
\end{equation}
Using \Cref{cor:separated-errors} replaces the optimization term by separate optimization-gap and feasibility-residual terms.

\subsection{Robust decisions from the reported set}

Let $\calA_{\mathrm{dec}}$ be a compact action set and let
$U:\calA_{\mathrm{dec}}\times R_\Theta\mathbb B_2^k\to\R$ be a utility function.  Assume that, uniformly over actions,
\begin{equation}
\label{eq:utility-lipschitz}
    |U(a,\theta)-U(a,\theta')|
    \le
    L_U\|\theta-\theta'\|_2.
\end{equation}
For a compact uncertainty set $K$, define the robust value
\begin{equation}
\label{eq:robust-value}
    V(K)
    :=
    \max_{a\in\calA_{\mathrm{dec}}}
    \min_{\theta\in K}U(a,\theta).
\end{equation}
Let $\widehat a_t$ be $\eps_t^{\mathrm{dec}}$-optimal for the reported set:
\begin{equation}
\label{eq:approx-robust-action}
    \min_{\theta\in\widehat\Theta_t^R}
    U(\widehat a_t,\theta)
    \ge
    V(\widehat\Theta_t^R)-\eps_t^{\mathrm{dec}}.
\end{equation}

\begin{theorem}[Robust-value transfer]
\label{thm:decision-transfer}
If
$\Theta(P)\subseteq\widehat\Theta_t^R$ and
$d_H(\widehat\Theta_t^R,\Theta(P))\le e_t$, then
\begin{equation}
\label{eq:robust-value-gap}
    0
    \le
    V\bigl(\Theta(P)\bigr)
    -V\bigl(\widehat\Theta_t^R\bigr)
    \le
    L_Ue_t,
\end{equation}
and
\begin{equation}
\label{eq:robust-action-gap}
    \min_{\theta\in\Theta(P)}U(\widehat a_t,\theta)
    \ge
    V\bigl(\Theta(P)\bigr)
    -L_Ue_t-\eps_t^{\mathrm{dec}}.
\end{equation}
Thus the reducible decision loss is controlled by the same four terms in \eqref{eq:end-to-end-box}; the nonzero diameter of the identified set is not incorrectly counted as estimation error.
\end{theorem}

\subsection{Dyadic statistical-precision optimization}

We now exploit the fact that $r_t$ changes slowly and that optimization error below its scale is statistically invisible.  For simplicity, assume that every $\calU_v$ is convex and compact and that the map $u\mapsto J_t(v;u)$ is convex.  This holds whenever $\rho_v$ is a distance to a convex cone composed with an affine map.

\begin{algorithm}[t]
\caption{Doubly-Anytime Certificate Solver (\DACS)}
\label{alg:dacs}
\begin{algorithmic}[1]
\Require Direction net $\calV_\eta$; domains $(\calU_v)_{v\in\calV_\eta}$; confidence level $\delta$; radius $R_\Theta$; target optimization scale $B_vr_t$.
\State Initialize an arbitrary $u_v\in\calU_v$ for every $v\in\calV_\eta$.
\For{$t=1,2,\ldots$}
    \State Observe $X_t=\phi(Z_t)$ and update $\widehat\mu_t$.
    \If{$t$ is a power of two}
        \For{each $v\in\calV_\eta$ in parallel}
            \State Starting from the previous $u_v$, minimize $J_t(v;u)$ over $\calU_v$ until a certified corrected-objective gap at most $B_vr_t(d,\delta)$ is obtained.
            \State Replace $u_v$ by the returned iterate.
        \EndFor
    \EndIf
    \For{each $v\in\calV_\eta$}
        \State Set $U_t(v)\gets J_t(v;u_v)$ using the current $\widehat\mu_t$ and $r_t(d,\delta)$.
    \EndFor
    \State Report $\widehat\Theta_t^R$ from \eqref{eq:outer-set}, and optionally an action satisfying \eqref{eq:approx-robust-action}.
\EndFor
\end{algorithmic}
\end{algorithm}

The algorithm remains valid even if any epoch solve is interrupted early, because its current objective value is still a certificate.  The stated stopping tolerance is used only for the width guarantee.

\begin{theorem}[Accuracy of epochal reoptimization]
\label{thm:epochal-accuracy}
Run \Cref{alg:dacs}, and let
\[
    s(t):=2^{\lfloor\log_2t\rfloor}
\]
be the latest epoch.  Suppose the epoch-$s$ iterate satisfies
\[
    J_s(v;u_v)
    \le
    J_s^*(v)+B_vr_s(d,\delta).
\]
Then, on the event in \Cref{thm:stitched-dictionary}, for every
$t\in[s,2s)$,
\begin{equation}
\label{eq:epochal-support-error}
    0
    \le
    J_t(v;u_v)-h_P(v)
    \le
    a_v+7B_vr_t(d,\delta).
\end{equation}
Hence
\begin{equation}
\label{eq:epochal-set-error}
    d_H\bigl(\widehat\Theta_t^R,\Theta(P)\bigr)
    \le
    \max_{v\in\calV_\eta}a_v
    +7\max_{v\in\calV_\eta}B_vr_t(d,\delta)
    +2R_\Theta\eta.
\end{equation}
The constant seven is not optimized; the important point is that reusing a certificate for an entire dyadic epoch preserves the statistical order.
\end{theorem}

\subsection{Generic first-order-oracle complexity}

Fix a norm on the certificate domain.  Suppose that, for direction $v$, $\calU_v$ has diameter at most $D_v$ and every objective $J_t(v;\cdot)$ is $L_v$-Lipschitz.  Projected subgradient descent with the standard averaged iterate guarantees
\begin{equation}
\label{eq:subgradient-rate}
    J_t(v;u_m)-J_t^*(v)
    \le
    \frac{L_vD_v}{\sqrt m}.
\end{equation}

\begin{theorem}[Linear cumulative oracle cost]
\label{thm:linear-oracle-cost}
Assume $B_v>0$ and use
\begin{equation}
\label{eq:epoch-iterations}
    m_s(v)
    :=
    \left\lceil
      \left(
        \frac{L_vD_v}{B_vr_s(d,\delta)}
      \right)^2
    \right\rceil
\end{equation}
subgradient calls at each dyadic epoch $s$.  Then \Cref{thm:epochal-accuracy} holds, and the total number of first-order calls for direction $v$ through horizon $T$ is at most
\begin{equation}
\label{eq:linear-total-calls}
    1+\lfloor\log_2T\rfloor
    +
    \frac{L_v^2D_v^2}{4B_v^2}T.
\end{equation}
The calls for different support directions are parallelizable.  In contrast, applying the same from-scratch rate at every time $t$ gives the upper bound
\[
    \sum_{t=1}^T
    \Theta\!\left(
      \frac{L_v^2D_v^2}{B_v^2r_t(d,\delta)^2}
    \right)
    =
    \widetilde\Theta(T^2)
\]
for the naive schedule.
\end{theorem}

The theorem does not assume warm-start acceleration; it follows solely from matching optimization tolerance to statistical resolution and from reoptimizing on a geometric clock.  Specialized linear, conic, or strongly convex solvers can be substituted to obtain sharper problem-dependent bounds.

\subsection{Why both statistical penalties are necessary}

The stitched radius has two conceptually distinct complexity terms.  The first is the price of selecting among many observable coordinates; the second is the price of monitoring forever.

\begin{theorem}[Lower bounds for certificate selection and monitoring]
\label{thm:statistical-lower-bounds}
There are universal constants $c_0,c_1,c_2>0$ with the following properties.
\begin{enumerate}[label=(\alph*),leftmargin=1.8em]
    \item For every $t$ and every $2\le d\le\exp(c_0t)$, there exists an iid process $X_s\in\{-1,1\}^d$ with mean zero such that
    \begin{equation}
    \label{eq:dimension-lower-bound}
        \Pp\!\left(
          \max_{1\le j\le d}
          |\widehat\mu_{t,j}|
          \ge
          c_1\sqrt{\frac{\log d}{t}}
        \right)
        \ge c_2.
    \end{equation}
    Thus any fixed-time guarantee uniform over the coordinate certificates must pay $\Omega(\sqrt{\log d/t})$.

    \item For iid Rademacher observations in one dimension,
    \begin{equation}
    \label{eq:lil-lower-bound}
        \limsup_{t\to\infty}
        \sqrt{\frac{t}{2\log\log t}}
        |\widehat\mu_t|
        =1
        \qquad\text{almost surely}.
    \end{equation}
    Hence any time-uniform boundary that is
    $o(\sqrt{\log\log t/t})$ eventually is crossed with probability one.
\end{enumerate}
Consequently, \eqref{eq:radius-order} is order optimal in its separate dependence on dictionary size and monitoring horizon, up to constants and the confidence term.
\end{theorem}

\section{Structured Multi-Marginal Optimal-Transport Certificates}
\label{sec:ot}

We now instantiate the framework in the motivating causal inverse problem.  The latent object is the joint law of potential outcomes, the observable moments are their marginals, and dual certificates are Kantorovich potentials.  The main algorithmic point is that approximate feasibility has an exact, computable interpretation as a maximum violated transport inequality.

\subsection{Discrete causal multi-marginal transport}

Consider $K$ potential outcomes
\[
    Y(1),\ldots,Y(K)\in[m]:=\{1,\ldots,m\}.
\]
Let $\mu_a\in\Delta_m$ be the identifiable marginal law of $Y(a)$.  The unknown joint law is a coupling
\[
    \pi\in\Pi(\mu_1,\ldots,\mu_K)
    :=
    \left\{
      \pi\in\Delta_{m^K}:
      \pi_a=\mu_a\text{ for every }a
    \right\}.
\]
Let $g_1,\ldots,g_k:[m]^K\to\R$ be latent causal scores and define
\[
    \Psi(\pi)
    :=
    \left(
      \E_\pi g_1(Y),\ldots,\E_\pi g_k(Y)
    \right).
\]
The identified set is
\begin{equation}
\label{eq:mot-identified-set}
    \Theta_{\OT}(\mu_1,\ldots,\mu_K)
    :=
    \{\Psi(\pi):\pi\in\Pi(\mu_1,\ldots,\mu_K)\}.
\end{equation}
For $v\in\Sph^{k-1}$, write
\[
    g_v(y):=\sum_{\ell=1}^k v_\ell g_\ell(y).
\]
The support problem is
\begin{equation}
\label{eq:mot-primal}
    h_\mu(v)
    =
    \max_{\pi\in\Pi(\mu_1,\ldots,\mu_K)}
    \sum_{y\in[m]^K}g_v(y)\pi(y).
\end{equation}
This is the conic model of \Cref{sec:model} with the nonnegative orthant cone and the $\ell_1$ norm on couplings.  Hence $R_Q=1$.

The exact dual is
\begin{equation}
\label{eq:mot-dual}
\begin{aligned}
    h_\mu(v)
    =
    \min_{\varphi_1,\ldots,\varphi_K}
    \quad&
    \sum_{a=1}^K
    \sum_{y_a=1}^m
    \mu_a(y_a)\varphi_a(y_a)\\
    \text{subject to}\quad&
    \sum_{a=1}^K\varphi_a(y_a)
    \ge
    g_v(y_1,\ldots,y_K)
    \quad
    \forall y\in[m]^K.
\end{aligned}
\end{equation}
The potential tuple has only $Km$ variables, but it is constrained by $m^K$ inequalities.

For an arbitrary potential tuple $\varphi=(\varphi_1,\ldots,\varphi_K)$, define
\begin{equation}
\label{eq:mot-residual}
    \rho_v(\varphi)
    :=
    \max_{y\in[m]^K}
    \left[
      g_v(y)-\sum_{a=1}^K\varphi_a(y_a)
    \right]_+.
\end{equation}

\begin{proposition}[Any-potential transport certificate]
\label{prop:any-potential}
For every potential tuple $\varphi$,
\begin{equation}
\label{eq:any-potential-bound}
    h_\mu(v)
    \le
    \sum_{a=1}^K\mu_a^\top\varphi_a
    +\rho_v(\varphi).
\end{equation}
Moreover, $\rho_v(\varphi)=0$ if and only if $\varphi$ is feasible for \eqref{eq:mot-dual}.
\end{proposition}

Thus the separation oracle and the inferential correction are the same computation.  A solver need not conceal an infeasible iterate: it reports the raw dual score together with the maximum violation.

\subsection{Sequentially observed marginals}

For clarity, suppose that at each round $t$ we observe one independent draw
\[
    Z_t=(Y_{t,1},\ldots,Y_{t,K}),
    \qquad
    Y_{t,a}\sim\mu_a,
\]
with independence across arms and time.  This batched formulation is equivalent to running $K$ marginal streams on their own clocks.  In a randomized trial with one observed arm per unit, bounded inverse-propensity features produce the same moment vector after rescaling by the minimum assignment probability.

Let $d=Km$ and define one-hot observable features
\[
    \phi_{a,y}(Z_t):=\1\{Y_{t,a}=y\}.
\]
Then $\E\phi_{a,y}(Z_t)=\mu_a(y)$.  The coefficient vector $\alpha$ is the concatenation of the potentials, and the observable score is
\[
    f_\varphi(Z_t)=\sum_{a=1}^K\varphi_a(Y_{t,a}).
\]
Fix a gauge and a box $\Phi_v\subseteq[-H,H]^{Km}$ containing at least one optimal dual tuple; equivalently, one may retain the restricted-dual approximation term if the box is only approximate.  Let
\[
    B_v:=\sup_{\varphi\in\Phi_v}\|\varphi\|_1\le KmH.
\]
The sequentially certified transport objective is
\begin{equation}
\label{eq:sequential-mot-objective}
\begin{aligned}
    J_t^{\OT}(v;\varphi)
    :={}&
    \sum_{a=1}^K\widehat\mu_{t,a}^\top\varphi_a
    +r_t(Km,\delta)\|\varphi\|_1
    +\rho_v(\varphi).
\end{aligned}
\end{equation}
By \Cref{thm:doubly-anytime}, every value of \eqref{eq:sequential-mot-objective} is a valid upper bound on \eqref{eq:mot-primal}, simultaneously over time, direction, potential selection, and solver iteration.

\subsection{Treewidth-parameterized separation}

The residual computation in \eqref{eq:mot-residual} is exponential for an unstructured table $g_v$.  It becomes efficient when the latent payoff has sparse interactions.  Let $\calG_v=(V,\calE_v)$ be a factor hypergraph with variable set $V=[K]$, and suppose
\begin{equation}
\label{eq:payoff-factorization}
    g_v(y_1,\ldots,y_K)
    =
    \sum_{F\in\calE_v}g_{v,F}(y_F).
\end{equation}
Let $(\mathsf T,\{B_r:r\in\mathsf T\})$ be a tree decomposition of the primal graph of this factorization, with
\[
    \max_{r\in\mathsf T}|B_r|-1=w.
\]
Every factor scope is contained in some bag.  The unary terms $-\varphi_a(y_a)$ do not increase the treewidth.

\begin{theorem}[Treewidth separation oracle]
\label{thm:treewidth-separation}
Given a width-$w$ tree decomposition, the value $\rho_v(\varphi)$ and a maximally violated configuration
\[
    y^*\in\argmax_{y\in[m]^K}
    \left\{
      g_v(y)-\sum_{a=1}^K\varphi_a(y_a)
    \right\}
\]
can be computed by max-sum dynamic programming in
\begin{equation}
\label{eq:treewidth-time}
    \mathcal O\bigl(|\mathsf T|m^{w+1}\bigr)
\end{equation}
operations and
\begin{equation}
\label{eq:treewidth-memory}
    \mathcal O\bigl(|\mathsf T|m^w\bigr)
\end{equation}
memory.  For constant $w$, the separation problem is polynomial in $K$ and $m$, even though the primal coupling has $m^K$ entries.
\end{theorem}

The theorem reveals the precise computational parameter of structured causal MOT: it is not the number of potential outcomes alone, but the treewidth of the interaction pattern in the target functional.  Global functionals can remain hard even when the observed marginals are simple.

\subsection{A practical cutting-plane algorithm}

At a fixed time $t$, let $S\subseteq[m]^K$ be a set of currently enforced configurations.  Consider the restricted linear program
\begin{equation}
\label{eq:restricted-mot-lp}
\begin{aligned}
    \min_{\varphi\in\Phi_v}\quad&
    \sum_{a=1}^K\widehat\mu_{t,a}^\top\varphi_a
    +r_t(Km,\delta)\|\varphi\|_1\\
    \text{subject to}\quad&
    \sum_{a=1}^K\varphi_a(y_a)\ge g_v(y)
    \qquad\forall y\in S.
\end{aligned}
\end{equation}
The $\ell_1$ term is linearized with standard auxiliary variables.

\begin{algorithm}[t]
\caption{Residual-Corrected Cutting Planes for Sequential MOT}
\label{alg:mot-cutting-plane}
\begin{algorithmic}[1]
\Require Time $t$, direction $v$, initial cut set $S$, statistical radius $r_t$, tolerance $\eps_t$.
\Repeat
    \State Solve \eqref{eq:restricted-mot-lp} to obtain $\varphi$ and a numerical restricted-LP gap $\zeta$.
    \State Use \Cref{thm:treewidth-separation} to compute $y^*$ and $\rho=\rho_v(\varphi)$.
    \State Report the valid support certificate
    \[
        U_t(v)
        =
        \sum_a\widehat\mu_{t,a}^\top\varphi_a
        +r_t\|\varphi\|_1
        +\rho.
    \]
    \If{$\rho+\zeta\le\eps_t$}
        \State \Return $(\varphi,U_t(v),S)$.
    \Else
        \State $S\gets S\cup\{y^*\}$.
    \EndIf
\Until{stopped externally}
\end{algorithmic}
\end{algorithm}

Every pass through the loop emits a valid bound.  If the restricted problem is solved to gap $\zeta$, its raw objective is at most the optimum of the full statistically regularized feasible dual plus $\zeta$.  Therefore the reported residual-corrected value is within $\rho+\zeta$ of that optimum.  Choosing
\[
    \eps_t\asymp B_vr_t(Km,\delta)
\]
implements the statistical-precision stopping principle.

\begin{proposition}[Cutting-plane certificate quality]
\label{prop:cutting-plane-quality}
Let $J_{t,\mathrm{feas}}^{\OT,*}(v)$ be the optimum of \eqref{eq:restricted-mot-lp} with all $m^K$ constraints.  At any iteration of \Cref{alg:mot-cutting-plane},
\begin{equation}
\label{eq:cutting-plane-quality}
    h_\mu(v)
    \le
    U_t(v)
    \le
    J_{t,\mathrm{feas}}^{\OT,*}(v)
    +\rho_v(\varphi)+\zeta.
\end{equation}
Consequently, stopping when $\rho+\zeta\le B_vr_t$ yields support error at most
\[
    a_v+3B_vr_t(Km,\delta)
\]
on the event in \Cref{thm:stitched-dictionary}.
\end{proposition}

\subsection{Oracle-polynomial implementation}

For a worst-case polynomial guarantee, use the ellipsoid method rather than a particular cut-management heuristic.  After fixing the gauge, linearizing $\|\varphi\|_1$, and imposing the box $\Phi_v$, the statistically regularized dual is a well-bounded rational linear program in $n_0=\Theta(Km)$ variables with exponentially many inequalities.  A violated inequality is exactly the output of \Cref{thm:treewidth-separation}.

\begin{theorem}[Oracle-polynomial doubly-anytime MOT]
\label{thm:oracle-polynomial-mot}
Assume the factor tables, marginals, and box bounds have total encoding length $L$, and a width-$w$ tree decomposition is supplied.  For every $t$, direction $v$, and additive tolerance $\eps>0$, the statistically regularized dual can be solved to optimization and feasibility error at most $\eps$ using
\begin{equation}
\label{eq:ellipsoid-separation-calls}
    \mathcal O\!\left(
      (Km)^2\bigl[L+\log(1/\eps)\bigr]
    \right)
\end{equation}
separation calls, up to standard well-boundedness constants.  The total arithmetic time is therefore
\begin{equation}
\label{eq:mot-total-time}
    \mathcal O\!\left(
      (Km)^2\bigl[L+\log(1/\eps)\bigr]
      |\mathsf T|m^{w+1}
    \right).
\end{equation}
At every intermediate iterate, adding the residual \eqref{eq:mot-residual} gives a valid support certificate.

If the program is solved only at dyadic sample sizes through horizon $T$ and to tolerance
$\eps_t\asymp B_vr_t(Km,\delta)$, the total number of separation calls is
\begin{equation}
\label{eq:mot-dyadic-calls}
    \mathcal O\!\left(
      (Km)^2
      \bigl[L\log T+(\log T)^2\bigr]
    \right)
\end{equation}
per support direction.
\end{theorem}

The dependence on $m^{w+1}$ is unavoidable for generic exact max-sum inference under standard complexity assumptions when treewidth is unbounded \citep{chandrasekaran2012complexity}.  Thus the theorem identifies both a tractable structural regime and the obstruction outside that regime.

\subsection{Binary benefit as the smallest instance}

For $K=2$, $m=2$, and
\[
    g(y_0,y_1)=\1\{y_1>y_0\},
\]
the partially identified probability of individual benefit has the sharp interval
\begin{equation}
\label{eq:binary-benefit-interval}
    \left[
      \max\{0,p_1-p_0\},
      \min\{p_1,1-p_0\}
    \right],
\end{equation}
where $p_a=\Pp(Y(a)=1)$.  This closed form is used in \Cref{sec:experiments} to isolate optional-stopping behavior without numerical optimization.  Higher-dimensional experiments use the residual-corrected cutting-plane algorithm.

\section{Experiments}
\label{sec:experiments}

The experiments isolate the three mechanisms in the theory: optional-stopping protection, computation allocated at statistical precision, and residual-corrected dual optimization.  They are not intended as a benchmark of a particular causal application.  All figures and CSV summaries are generated by
\texttt{experiments/generate\_figures.py} with fixed random seeds.

\subsection{Stopping-time coverage for a partially identified benefit probability}

We simulate the binary potential-outcome model in \eqref{eq:binary-benefit-interval} with
\[
    p_0=0.45,
    \qquad
    p_1=0.55,
\]
so the true identified interval is $[0.10,0.55]$.  Each round supplies one independent observation from each marginal.  The anytime outer interval uses \Cref{thm:stitched-dictionary} with $d=2$ and $\delta=0.05$.  The baseline repeatedly reuses a fixed-time one-sided Gaussian lower confidence bound for $p_1-p_0$.

The stopping rule terminates at the first time the reported lower endpoint exceeds the true lower endpoint.  By construction, such a crossing is a coverage failure.  Across $4000$ replications monitored through $4000$ observations per marginal, the repeatedly monitored pointwise bound crossed in $47.3\%$ of runs, whereas the stitched bound had no crossing in the simulation.  The latter is conservative because \eqref{eq:stitched-radius} is a simple bounded-increment construction rather than a variance-adaptive mixture boundary.

\begin{figure}[t]
    \centering
    \includegraphics[width=0.96\linewidth]{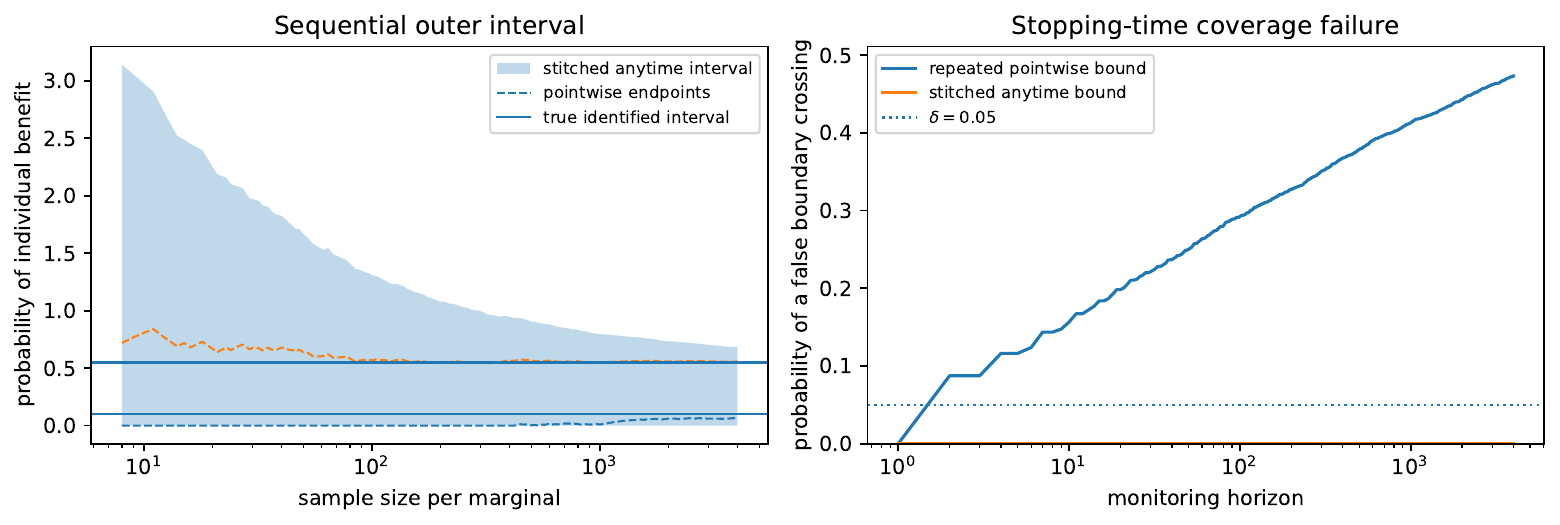}
    \caption{Binary OT partial identification under continuous monitoring.  Left: one representative path.  Right: cumulative probability that the reported lower endpoint crosses above its true value.  Reusing a fixed-time bound under monitoring causes severe undercoverage; the stitched certificate controls the entire path.}
    \label{fig:stopping-coverage}
\end{figure}

\subsection{The computational effect of dyadic reoptimization}

We next compare the generic oracle accounting in \Cref{thm:linear-oracle-cost}.  We set $d=1000$, $\delta=0.05$, and normalize $L_vD_v/B_v=1$.  A from-scratch method spends
$\lceil r_t^{-2}\rceil$ subgradient calls at every time, whereas \DACS spends this amount only at dyadic epochs.

At horizon $T=50{,}000$, the from-scratch accounting uses approximately $9.46$ million calls, while the dyadic schedule uses $509$.  The ratio is large because the experiment intentionally compares two black-box upper bounds and does not credit warm starts to either method.  The theoretical point is the scaling: the first curve is nearly quadratic in $T$, while the second is linear and piecewise constant between epochs.

\begin{figure}[t]
    \centering
    \includegraphics[width=0.96\linewidth]{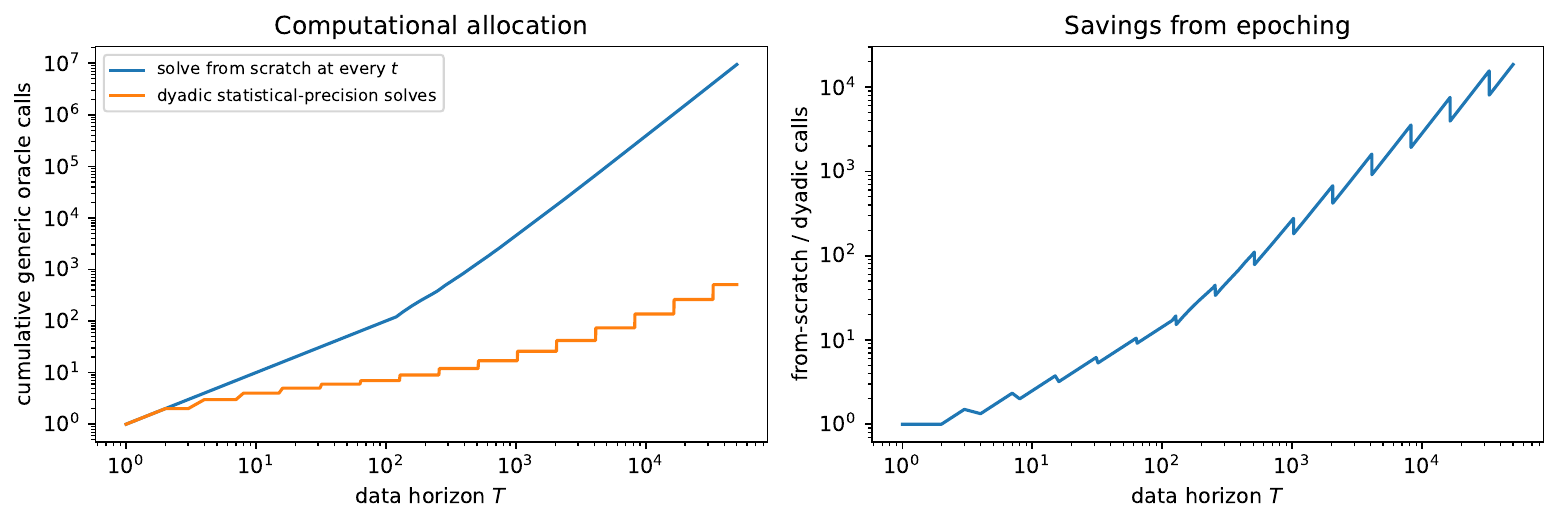}
    \caption{Generic first-order-oracle accounting.  Solving only at powers of two and only to the current confidence radius changes the cumulative upper bound from the from-scratch quadratic scale to the linear scale proved in \Cref{thm:linear-oracle-cost}.}
    \label{fig:epochal-complexity}
\end{figure}

\subsection{Residual-corrected cutting planes for structured MOT}

The final experiment uses $K=6$ potential outcomes with $m=3$ states.  The payoff is a random chain factorization, so the separation oracle has treewidth one.  The full dual contains $18$ potential variables and $3^6=729$ transport inequalities.  Starting from eight randomly selected inequalities, \Cref{alg:mot-cutting-plane} alternates between a restricted LP and max-sum separation.

The raw restricted objective can lie below the full dual optimum and is therefore not a certificate.  Adding the maximum violated inequality produces a valid upper bound at every iteration.  In this instance, the residual reaches numerical zero after $31$ cuts.  The corrected excess need not decrease monotonically---the restricted optimizer can move substantially after a new cut---but it converges to zero and is valid throughout.

\begin{figure}[t]
    \centering
    \includegraphics[width=0.96\linewidth]{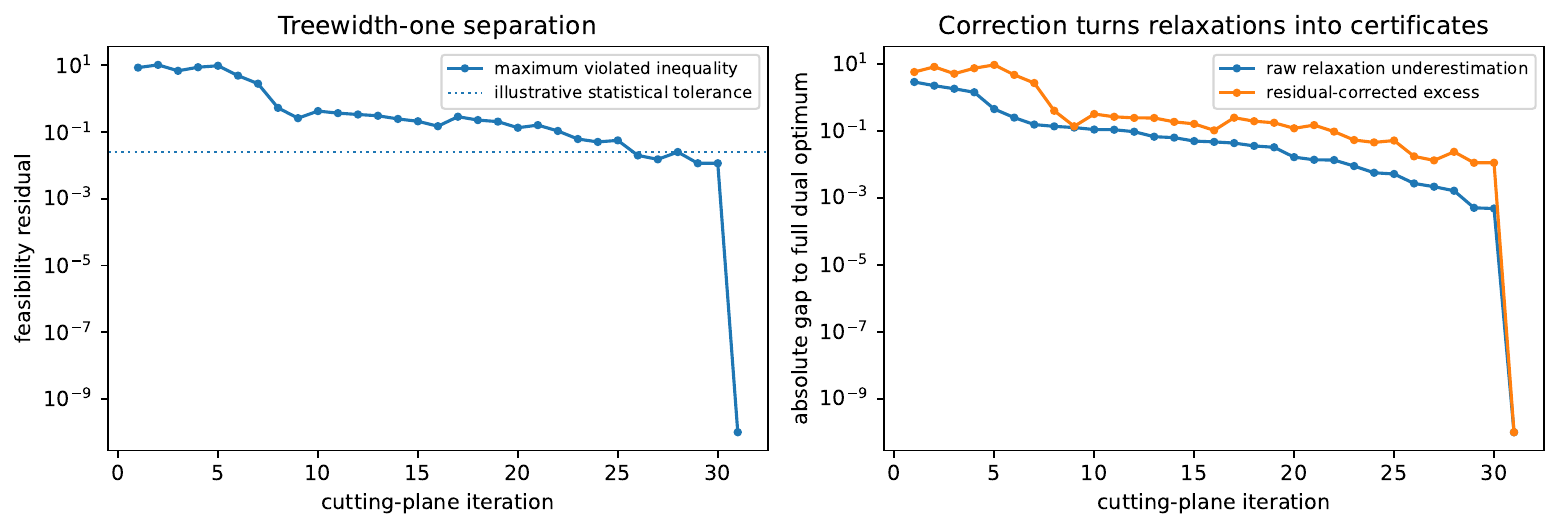}
    \caption{Residual-corrected cutting planes for a chain-structured six-marginal transport problem.  Left: maximum violated Kantorovich inequality.  Right: the raw restricted objective underestimates the full dual value, whereas adding the residual converts every iterate into a valid certificate and the excess vanishes at convergence.}
    \label{fig:mot-cutting-plane}
\end{figure}

\paragraph{Reproducibility.}
The project includes the exact script, generated figures, and numerical summaries.  Running \texttt{make figures} regenerates all plots; running \texttt{make} then compiles the manuscript.

\section{Discussion and Conclusion}
\label{sec:discussion}

The paper isolates a reusable algorithmic pattern:
\[
    \text{latent partial identification}
    \longrightarrow
    \text{observable conic witness}
    \longrightarrow
    \text{time-uniform witness optimization}.
\]
The key design choice is to make both statistical and numerical uncertainty part of the objective.  The term $r_t\|\alpha\|_1$ protects selection from a large observable dictionary, and the term $R_Q\rho_v$ protects interruption before dual feasibility.  Once these corrections are present, validity is pointwise in the optimization iterate and therefore automatically survives arbitrary solver stopping.

Several boundaries of the framework are worth making explicit.  First, the conic inverse model encodes the causal assumptions; no sequential argument repairs misspecification of $C$, $A$, $B$, or the observable moment map.  Second, the $\ell_1$ dictionary geometry is most useful when good certificates are sparse or have controlled coefficient mass.  Dense certificates may benefit from an ellipsoidal or variance-adaptive confidence sequence instead.  Third, a finite direction net is appropriate when the target dimension $k$ is modest.  High-dimensional identified sets require a separation-oracle representation of the outer set rather than explicit enumeration of an exponentially large net.  Fourth, the treewidth result concerns the factorization of the latent payoff and separation problem; arbitrary global multi-marginal costs remain exponentially difficult.

The algorithmic message is broader than the specific confidence radius or solver used here.  In a sequential inverse problem, numerical precision should be calibrated to inferential precision.  Solving an empirical dual program far beyond the current confidence radius expends computation without changing the certified conclusion; stopping before feasibility is harmless when the residual is converted into a soundness correction.  These two observations turn a static dual characterization into a doubly-anytime algorithm whose output is meaningful throughout both the data trajectory and the optimization trajectory.

\appendix
\section{Proofs for the Conic Model}
\label{app:conic-proofs}

\begin{proof}[Proof of \Cref{thm:approx-weak-duality}]
Fix $v$, $(\alpha,\lambda)$, and $q\in\calQ(P)$.  For any $\eps>0$, choose $s_\eps\in C^*$ satisfying
\[
    \|r_v(\alpha,\lambda)-s_\eps\|_{Q,*}
    \le
    \rho_v(\alpha,\lambda)+\eps.
\]
Write
\[
    e_\eps
    :=
    r_v(\alpha,\lambda)-s_\eps.
\]
By the definition of the residual vector,
\[
    M^\top v
    =
    A^\top\alpha+B^\top\lambda-s_\eps-e_\eps.
\]
Taking the inner product with $q$ and using
$Aq=\mu(P)$, $Bq=b$, $q\in C$, and $s_\eps\in C^*$ gives
\begin{align*}
    \langle v,Mq\rangle
    &=
    \mu(P)^\top\alpha+b^\top\lambda
    -\langle s_\eps,q\rangle
    -\langle e_\eps,q\rangle\\
    &\le
    \mu(P)^\top\alpha+b^\top\lambda
    +\|e_\eps\|_{Q,*}\|q\|_Q\\
    &\le
    \mu(P)^\top\alpha+b^\top\lambda
    +R_Q\{\rho_v(\alpha,\lambda)+\eps\}.
\end{align*}
Take the supremum over $q\in\calQ(P)$ and then let $\eps\downarrow0$.
\end{proof}

\begin{proof}[Proof of \Cref{prop:strong-duality}]
For fixed $v$, the support problem is the finite-dimensional conic program
\[
    \sup_{q\in C}
    \left\{
      \langle M^\top v,q\rangle:
      Aq=\mu(P),\ Bq=b
    \right\}.
\]
Its Lagrangian is
\[
    \mathcal L(q,\alpha,\lambda)
    =
    \langle M^\top v,q\rangle
    +\alpha^\top\{\mu(P)-Aq\}
    +\lambda^\top\{b-Bq\}.
\]
The supremum over $q\in C$ is finite precisely when
\[
    A^\top\alpha+B^\top\lambda-M^\top v\in C^*,
\]
in which case it equals
$\mu(P)^\top\alpha+b^\top\lambda$.  This gives the dual program
\eqref{eq:exact-dual-value}.  The relative-interior feasible point in
\Cref{ass:slater} is the standard conic Slater condition, so finite-dimensional
conic strong duality yields equality of the primal and dual values
\citep{rockafellar1970convex,ben-tal2001lectures}.  Dual attainment follows
under the stated bounded-level-set condition after removing gauge directions.

Under \Cref{ass:bounded-fiber}, $\Theta(P)$ is compact and convex.  A compact
convex set equals the intersection of its supporting halfspaces, so substituting
$h_P(v)=d_P(v)$ gives \eqref{eq:set-support-recovery}.
\end{proof}

\section{Proofs for Sequential Certificate Control}
\label{app:sequential-proofs}

\begin{lemma}[Maximal Hoeffding inequality]
\label{lem:maximal-hoeffding}
Let $(Y_s,\calF_s)_{s\ge1}$ be martingale differences satisfying
\[
    \E\{\exp(\lambda Y_s)\mid\calF_{s-1}\}
    \le
    \exp(\lambda^2/2)
    \qquad
    \text{for every }\lambda\in\R.
\]
Then, for every $n\ge1$ and $a>0$,
\[
    \Pp\!\left(
      \max_{1\le s\le n}
      \left|\sum_{i=1}^sY_i\right|
      \ge a
    \right)
    \le
    2\exp\!\left(-\frac{a^2}{2n}\right).
\]
\end{lemma}

\begin{proof}
For fixed $\lambda>0$,
\[
    L_s(\lambda)
    :=
    \exp\!\left(
      \lambda\sum_{i=1}^sY_i-\frac{\lambda^2s}{2}
    \right)
\]
is a nonnegative supermartingale.  If
$\sum_{i=1}^sY_i\ge a$ for some $s\le n$, then
\[
    L_s(\lambda)
    \ge
    \exp\!\left(\lambda a-\frac{\lambda^2n}{2}\right).
\]
Ville's inequality therefore gives
\[
    \Pp\!\left(
      \max_{s\le n}\sum_{i=1}^sY_i\ge a
    \right)
    \le
    \exp\!\left(-\lambda a+\frac{\lambda^2n}{2}\right).
\]
Choosing $\lambda=a/n$ yields $\exp(-a^2/(2n))$.  Apply the same argument to
$-Y_s$ and take a union bound.
\end{proof}

\begin{proof}[Proof of \Cref{thm:stitched-dictionary}]
Fix a coordinate $j$.  By \Cref{ass:martingale-moments},
\[
    Y_{s,j}:=X_{s,j}-\mu_j
\]
is a martingale difference.  Since $X_{s,j}\in[-1,1]$, conditional
Hoeffding's lemma gives
\[
    \E\{e^{\lambda Y_{s,j}}\mid\calF_{s-1}\}
    \le e^{\lambda^2/2}.
\]

For epoch $\ell\ge0$, define
\[
    I_\ell:=\{2^\ell,\ldots,2^{\ell+1}-1\},
    \qquad
    \delta_{j,\ell}
    :=
    \frac{6\delta}{\pi^2d(\ell+1)^2}.
\]
Apply \Cref{lem:maximal-hoeffding} with
$n=2^{\ell+1}$ and
\[
    a_{j,\ell}
    :=
    \sqrt{
      2\cdot2^{\ell+1}
      \log\!\left(\frac{2}{\delta_{j,\ell}}\right)
    }.
\]
The probability that
$|\sum_{s=1}^tY_{s,j}|\ge a_{j,\ell}$ for some
$t\le2^{\ell+1}$ is at most $\delta_{j,\ell}$.  On the complementary event,
for every $t\in I_\ell$,
\begin{align*}
    |\widehat\mu_{t,j}-\mu_j|
    &\le
    \frac{a_{j,\ell}}{2^\ell}\\
    &=
    2\sqrt{
      \frac{1}{2^\ell}
      \log\!\left(
        \frac{\pi^2d(\ell+1)^2}{3\delta}
      \right)
    }\\
    &\le
    \sqrt{
      \frac{8}{t}
      \log\!\left(
        \frac{\pi^2d(\ell+1)^2}{3\delta}
      \right)
    }
    =r_t(d,\delta).
\end{align*}
The last inequality uses $t<2^{\ell+1}$, and
$\kappa(t)=\ell+1$ on $I_\ell$.

Finally,
\[
    \sum_{j=1}^d\sum_{\ell=0}^\infty\delta_{j,\ell}
    =
    \frac{6\delta}{\pi^2}
    \sum_{\ell=0}^\infty\frac{1}{(\ell+1)^2}
    =\delta.
\]
A union bound proves \eqref{eq:coordinate-cs}.  H\"older's inequality gives
\[
    |(\widehat\mu_t-\mu)^\top\alpha|
    \le
    \|\widehat\mu_t-\mu\|_\infty\|\alpha\|_1,
\]
which proves \eqref{eq:continuum-cs} simultaneously for every $\alpha$.
\end{proof}

\begin{proof}[Proof of \Cref{thm:doubly-anytime}]
Work on the event in \Cref{thm:stitched-dictionary}.  Fix arbitrary
$t$, $v$, and $u=(\alpha,\lambda)$.  By \Cref{thm:approx-weak-duality},
\[
    h_P(v)
    \le
    \mu^\top\alpha+b^\top\lambda+R_Q\rho_v(u).
\]
By \eqref{eq:continuum-cs},
\[
    \mu^\top\alpha
    \le
    \widehat\mu_t^\top\alpha+r_t\|\alpha\|_1.
\]
Combining the inequalities gives
$h_P(v)\le J_t(v;u)$.  Since $t$, $v$, and $u$ were arbitrary, the inequality
holds for every possible algorithmic iterate on the same event.  Evaluating
this pathwise statement at random stopping indices proves
\eqref{eq:joint-stopping-validity}.
\end{proof}

\begin{proof}[Proof of \Cref{thm:support-error}]
The lower bound follows from \Cref{thm:doubly-anytime}.  For the upper bound,
fix $\xi>0$ and choose an exactly feasible
$u_\xi=(\alpha_\xi,\lambda_\xi)\in\calU_v$ satisfying
\[
    \mu^\top\alpha_\xi+b^\top\lambda_\xi
    \le
    h_P(v)+a_v+\xi.
\]
On the event in \Cref{thm:stitched-dictionary},
\begin{align*}
    J_t(v;u_\xi)
    &=
    \widehat\mu_t^\top\alpha_\xi
    +b^\top\lambda_\xi
    +r_t\|\alpha_\xi\|_1\\
    &\le
    \mu^\top\alpha_\xi+b^\top\lambda_\xi
    +2r_t\|\alpha_\xi\|_1\\
    &\le
    h_P(v)+a_v+\xi+2B_vr_t.
\end{align*}
Therefore
\[
    U_{t,m}(v)
    \le
    J_t^*(v)+\eps_{t,m}^{\mathrm{corr}}(v)
    \le
    h_P(v)+a_v+\xi+2B_vr_t
    +\eps_{t,m}^{\mathrm{corr}}(v).
\]
Let $\xi\downarrow0$.
\end{proof}

\begin{proof}[Proof of \Cref{cor:separated-errors}]
Use the same exactly feasible $u_\xi$ as in the previous proof.  On the
confidence event,
\[
    \widetilde J_t(v;u_\xi)
    \le
    h_P(v)+a_v+\xi+2B_vr_t.
\]
The assumed optimization certificate gives
\[
    \widetilde J_t(v;u_{t,m})
    \le
    h_P(v)+a_v+\xi+2B_vr_t
    +\eps_{t,m}^{\mathrm{opt}}(v).
\]
Add $R_Q\rho_v(u_{t,m})$ to both sides and let $\xi\downarrow0$.
\end{proof}

\section{Proofs for Set Reconstruction and Optimization}
\label{app:set-algorithm-proofs}

\begin{proof}[Proof of \Cref{thm:set-reconstruction}]
On the event in \Cref{thm:doubly-anytime}, every $\theta\in\Theta(P)$ satisfies
\[
    \langle v,\theta\rangle
    \le
    h_P(v)
    \le
    U_{t,m_t(v)}(v)
    \qquad
    \forall v\in\calV_\eta.
\]
By \Cref{ass:bounded-fiber}, $\theta\in R_\Theta\mathbb B_2^k$, so
$\Theta(P)\subseteq\widehat\Theta_t^R$.

For the distance bound, fix $w\in\Sph^{k-1}$ and choose
$v\in\calV_\eta$ with $\|w-v\|_2\le\eta$.  For every
$\theta\in\widehat\Theta_t^R$,
\begin{align*}
    \langle w,\theta\rangle
    &\le
    \langle v,\theta\rangle
    +\|w-v\|_2\|\theta\|_2\\
    &\le
    U_{t,m_t(v)}(v)+R_\Theta\eta\\
    &\le
    h_P(v)+e_t+R_\Theta\eta\\
    &\le
    h_P(w)+e_t+2R_\Theta\eta.
\end{align*}
The last step uses the $R_\Theta$-Lipschitz property of the support function:
$|h_P(v)-h_P(w)|\le R_\Theta\|v-w\|_2$.  Taking the supremum over
$\theta\in\widehat\Theta_t^R$ gives
\[
    h_{\widehat\Theta_t^R}(w)-h_P(w)
    \le e_t+2R_\Theta\eta.
\]
Since $\Theta(P)\subseteq\widehat\Theta_t^R$, the support-function difference
is nonnegative.  Taking the supremum over $w$ and using the support-function
characterization of Hausdorff distance for compact convex sets proves
\eqref{eq:hausdorff-net-bound}.
\end{proof}

\begin{proof}[Proof of \Cref{thm:decision-transfer}]
Because $\Theta(P)\subseteq\widehat\Theta_t^R$, enlarging the uncertainty set
can only decrease the maximin value, so
\[
    V(\widehat\Theta_t^R)\le V(\Theta(P)).
\]
Let $e_t=d_H(\widehat\Theta_t^R,\Theta(P))$.  For any action $a$ and any
$\widehat\theta\in\widehat\Theta_t^R$, there exists
$\theta\in\Theta(P)$ with
$\|\widehat\theta-\theta\|_2\le e_t$.  Hence
\[
    U(a,\widehat\theta)
    \ge
    U(a,\theta)-L_Ue_t
    \ge
    \min_{z\in\Theta(P)}U(a,z)-L_Ue_t.
\]
Taking the minimum over $\widehat\theta\in\widehat\Theta_t^R$ and then the
maximum over $a$ gives
\[
    V(\widehat\Theta_t^R)
    \ge
    V(\Theta(P))-L_Ue_t,
\]
which proves \eqref{eq:robust-value-gap}.  Finally,
\begin{align*}
    \min_{\theta\in\Theta(P)}U(\widehat a_t,\theta)
    &\ge
    \min_{\theta\in\widehat\Theta_t^R}U(\widehat a_t,\theta)\\
    &\ge
    V(\widehat\Theta_t^R)-\eps_t^{\mathrm{dec}}\\
    &\ge
    V(\Theta(P))-L_Ue_t-\eps_t^{\mathrm{dec}}.
\end{align*}
\end{proof}

\begin{proof}[Proof of \Cref{thm:epochal-accuracy}]
Let $s=s(t)$.  Since $t\in[s,2s)$, the dyadic epoch index is the same for $s$
and $t$, and therefore
\begin{equation}
\label{eq:radius-epoch-ratio-proof}
    r_t\le r_s\le\sqrt2\,r_t.
\end{equation}
Write $u_v=(\alpha_v,\lambda_v)$ for the iterate computed at epoch $s$.  On the
confidence event,
\begin{align*}
    J_t(v;u_v)-J_s(v;u_v)
    ={}&
    (\widehat\mu_t-\widehat\mu_s)^\top\alpha_v
    +(r_t-r_s)\|\alpha_v\|_1\\
    \le{}&
    \|\widehat\mu_t-\widehat\mu_s\|_\infty B_v\\
    \le{}&
    (r_t+r_s)B_v.
\end{align*}
The residual and deterministic offset do not change with $t$, and the
confidence-radius difference is nonpositive.  By the epoch optimization
guarantee and the proof of \Cref{thm:support-error},
\[
    J_s(v;u_v)
    \le
    J_s^*(v)+B_vr_s
    \le
    h_P(v)+a_v+3B_vr_s.
\]
Consequently,
\begin{align*}
    J_t(v;u_v)-h_P(v)
    &\le
    a_v+4B_vr_s+B_vr_t\\
    &\le
    a_v+(4\sqrt2+1)B_vr_t\\
    &\le
    a_v+7B_vr_t.
\end{align*}
The lower bound follows from \Cref{thm:doubly-anytime}.  Applying
\Cref{thm:set-reconstruction} proves \eqref{eq:epochal-set-error}.
\end{proof}

\begin{proof}[Proof of \Cref{thm:linear-oracle-cost}]
The rate \eqref{eq:subgradient-rate} and the choice \eqref{eq:epoch-iterations}
imply an epoch gap at most $B_vr_s$, so \Cref{thm:epochal-accuracy} applies.
For the oracle count, sum over dyadic epochs $s\le T$:
\begin{align*}
    \sum_{s\le T:\,s\text{ dyadic}}m_s(v)
    &\le
    1+\lfloor\log_2T\rfloor
    +\frac{L_v^2D_v^2}{B_v^2}
      \sum_{s\le T:\,s\text{ dyadic}}\frac{1}{r_s^2}.
\end{align*}
The logarithm in \eqref{eq:stitched-radius} is larger than one, so
\[
    \frac1{r_s^2}\le\frac{s}{8}.
\]
The sum of powers of two not exceeding $T$ is less than $2T$.  Therefore
\[
    \sum_{s\le T:\,s\text{ dyadic}}\frac1{r_s^2}
    \le\frac{T}{4},
\]
which gives \eqref{eq:linear-total-calls}.
\end{proof}

\section{Proofs for Structured Multi-Marginal Transport}
\label{app:ot-proofs}

\begin{proof}[Proof of \Cref{prop:any-potential}]
By the definition of $\rho_v(\varphi)$,
\[
    g_v(y)
    \le
    \sum_{a=1}^K\varphi_a(y_a)+\rho_v(\varphi)
    \qquad
    \forall y\in[m]^K.
\]
Integrate this inequality under any coupling
$\pi\in\Pi(\mu_1,\ldots,\mu_K)$.  Since $\pi$ has marginals $\mu_a$ and total
mass one,
\[
    \E_\pi g_v(Y)
    \le
    \sum_{a=1}^K\mu_a^\top\varphi_a+\rho_v(\varphi).
\]
Taking the supremum over $\pi$ proves \eqref{eq:any-potential-bound}.  The
residual is zero exactly when every Kantorovich inequality is satisfied.
\end{proof}

\begin{proof}[Proof of \Cref{thm:treewidth-separation}]
Define the max-sum objective
\[
    F_\varphi(y)
    :=
    \sum_{F\in\calE_v}g_{v,F}(y_F)
    -\sum_{a=1}^K\varphi_a(y_a).
\]
Assign each factor $g_{v,F}$ to a bag containing $F$, and assign each unary
potential term to a bag containing its variable.  Root the tree decomposition.
For an edge from a child bag $r$ to its parent $p$, let
$S_{rp}=B_r\cap B_p$ be the separator.  The message from $r$ to $p$ is the
function on assignments $z\in[m]^{S_{rp}}$ obtained by maximizing the sum of
all factors assigned to the subtree rooted at $r$, subject to the separator
assignment $z$.  Computing one message enumerates at most $m^{|B_r|}$ bag
assignments and therefore takes $\mathcal O(m^{w+1})$ operations.  There are
$\mathcal O(|\mathsf T|)$ directed messages, so the total time is
$\mathcal O(|\mathsf T|m^{w+1})$.  Each stored message has at most $m^w$
entries, giving the memory bound.  Standard back pointers recover a maximizing
global assignment.  Taking its positive part yields $\rho_v(\varphi)$.
\end{proof}

\begin{proof}[Proof of \Cref{prop:cutting-plane-quality}]
Let
\[
    F_t(\varphi)
    :=
    \sum_a\widehat\mu_{t,a}^\top\varphi_a
    +r_t\|\varphi\|_1.
\]
Let $F_{t,S}^*$ be the optimum of the restricted program with cut set $S$.
Because the restricted feasible region contains the full feasible region,
\[
    F_{t,S}^*\le J_{t,\mathrm{feas}}^{\OT,*}(v).
\]
If the numerical restricted solve has gap at most $\zeta$, then
\[
    F_t(\varphi)
    \le
    F_{t,S}^*+\zeta
    \le
    J_{t,\mathrm{feas}}^{\OT,*}(v)+\zeta.
\]
Adding $\rho_v(\varphi)$ gives the upper bound in
\eqref{eq:cutting-plane-quality}; the lower bound is
\Cref{prop:any-potential} combined with the confidence correction.

On the confidence event, the same comparison with an exactly feasible
restricted-dual approximant gives
\[
    J_{t,\mathrm{feas}}^{\OT,*}(v)
    \le
    h_\mu(v)+a_v+2B_vr_t.
\]
If $\rho+\zeta\le B_vr_t$, then
\[
    U_t(v)-h_\mu(v)
    \le
    a_v+3B_vr_t.
\]
\end{proof}

\begin{proof}[Proof of \Cref{thm:oracle-polynomial-mot}]
After introducing nonnegative variables $s_i$ satisfying
$-s_i\le\varphi_i\le s_i$, the $\ell_1$-regularized objective is linear.  The
box $\Phi_v$, gauge constraints, and auxiliary-variable constraints give an
explicit well-bounded rational polytope in $n_0=\Theta(Km)$ variables.  The
remaining exponentially many inequalities are the Kantorovich constraints.
Given a query point, \Cref{thm:treewidth-separation} either certifies all such
constraints or returns a violated one.

The optimization--separation equivalence for rational polytopes implies that
the ellipsoid method finds an additive-$\eps$ solution using
\[
    \mathcal O\!\left(
      n_0^2[L+\log(1/\eps)]
    \right)
\]
separation calls, up to the standard inner- and outer-radius encoding terms
absorbed into $L$ \citep{grotschel1988geometric}.  Multiplying by the cost of
one treewidth separation call gives \eqref{eq:mot-total-time}.  At any query
point, \Cref{prop:any-potential} supplies a valid residual-corrected
certificate, independently of ellipsoid convergence.

For dyadic times $s=2^j\le T$, the target tolerance is
$\eps_s\asymp B_vr_s$.  Since
$\log(1/r_s)=\mathcal O(j+L)$, summing the separation-call bound over
$j=0,\ldots,\lfloor\log_2T\rfloor$ gives
\[
    \mathcal O\!\left(
      (Km)^2\{L\log T+(\log T)^2\}
    \right).
\]
\end{proof}

\section{Statistical Lower Bounds}
\label{app:lower-bounds}

We record a standard moderate-deviation lower bound for Rademacher sums.  It is
included only to make the dictionary-size argument explicit.

\begin{lemma}[Rademacher moderate-deviation lower bound]
\label{lem:rademacher-lower-tail}
There are universal constants $c,C,c'>0$ such that, if
$\xi_1,\ldots,\xi_t$ are iid Rademacher random variables and
$0\le x\le c\sqrt t$, then
\begin{equation}
\label{eq:rademacher-lower-tail}
    \Pp\!\left(
      \sum_{s=1}^t\xi_s\ge x\sqrt t
    \right)
    \ge
    \frac{c'}{x+1}\exp(-Cx^2).
\end{equation}
\end{lemma}

\begin{proof}
This follows from Stirling's bounds applied to the binomial masses
\[
    2^{-t}\binom{t}{(t+j)/2}
\]
for $j$ in a block of admissible lattice points of length
$\Theta(\sqrt t/(x+1))$ immediately above $x\sqrt t$.  Throughout this block,
the ratio form of Stirling's formula gives a mass at least
$c_0t^{-1/2}e^{-C_0x^2}$.  Summing the block yields
\eqref{eq:rademacher-lower-tail}.  This is the usual elementary proof of a
moderate-deviation lower bound for symmetric binomial tails.
\end{proof}

\begin{proof}[Proof of \Cref{thm:statistical-lower-bounds}]
For part (a), let every $X_s\in\{-1,1\}^d$ have independent Rademacher
coordinates, independently across $s$.  Then the coordinate sums
\[
    S_{t,j}:=\sum_{s=1}^tX_{s,j}
\]
are independent across $j$.  Choose a sufficiently small universal constant
$c_1>0$ and set
\[
    x=c_1\sqrt{\log d}.
\]
If $d\le e^{c_0t}$ for sufficiently small $c_0$, then
$x\le c\sqrt t$, so \Cref{lem:rademacher-lower-tail} applies.  By choosing
$c_1$ so that $Cc_1^2\le1/4$, we obtain
\[
    p_d
    :=
    \Pp\!\left(
      |S_{t,j}|
      \ge
      c_1\sqrt{t\log d}
    \right)
    \ge
    \frac{c_3d^{-1/4}}{1+\sqrt{\log d}}.
\]
Independence across coordinates gives
\[
    \Pp\!\left(
      \max_{j\le d}|S_{t,j}|
      \ge c_1\sqrt{t\log d}
    \right)
    =1-(1-p_d)^d
    \ge1-e^{-dp_d}.
\]
The last expression is bounded below by a universal positive constant for all
$d\ge2$.  Dividing by $t$ proves \eqref{eq:dimension-lower-bound}, after
adjusting constants.

Part (b) is the Hartman--Wintner law of the iterated logarithm for iid mean-zero
variance-one variables \citep{hartman1941law}.  If a boundary
$b_t=o(\sqrt{\log\log t/t})$ eventually, then \eqref{eq:lil-lower-bound}
implies $|\widehat\mu_t|>b_t$ infinitely often almost surely.  Such a boundary
cannot have nontrivial time-uniform coverage.
\end{proof}

\section{Experimental Details}
\label{app:experimental-details}

All experiments use NumPy, SciPy, and Matplotlib.  The random seeds are fixed in
\path{experiments/generate_figures.py}.  The generated CSV files in
\texttt{results/} contain the plotted numerical summaries.

\paragraph{Stopping-time experiment.}
We use $4000$ Monte Carlo replications and a horizon of $4000$ observations per
marginal.  The anytime interval applies \eqref{eq:stitched-radius} to the two
Bernoulli marginal means.  The pointwise comparator uses the true fixed-time
standard deviation of the difference $\widehat p_1-\widehat p_0$ and a
one-sided $95\%$ Gaussian critical value.  Giving the baseline the true
variance makes the failure attributable to repeated monitoring rather than
variance estimation.

\paragraph{Epochal oracle accounting.}
We normalize $L_vD_v/B_v=1$ and count the generic subgradient upper bound
$\lceil r_t^{-2}\rceil$.  The from-scratch curve sums this quantity over all
$t\le T$.  The dyadic curve sums it only over powers of two and holds the
cumulative total constant between epochs.  This experiment plots theorem-level
oracle accounting; it does not time a particular software implementation.

\paragraph{Structured MOT experiment.}
The payoff contains random unary factors and random adjacent-pair factors on a
chain with $K=6$ variables and $m=3$ states.  The marginal distributions are
independent Dirichlet draws.  The restricted dual is solved with
\texttt{scipy.optimize.linprog}; the $\ell_1$ penalty is linearized with
auxiliary variables.  The maximum violated inequality is computed both by a
chain max-sum dynamic program and by exhaustive enumeration over all $3^6$
configurations, and the script asserts numerical equality.  Exhaustive
enumeration is used only as a test oracle; the plotted cutting-plane algorithm
uses the dynamic-programming maximizer.

\end{document}